\documentclass[11pt]{amsart}
\usepackage{amsthm,amssymb,amsmath}
\usepackage[a4paper,total={6.5in,8in}]{geometry}
\usepackage[T1]{fontenc}
\usepackage{lmodern,microtype}
\usepackage{placeins}
\usepackage[dvipsnames,svgnames,table]{xcolor}
\usepackage{tikz}
\usetikzlibrary{arrows.meta,calc,decorations.pathreplacing}
\usepackage[colorlinks=true,linkcolor=RoyalBlue,urlcolor=RoyalBlue,citecolor=black]{hyperref}
\usepackage[nameinlink,capitalise,noabbrev]{cleveref}
\newcommand{\R}{\mathbb R}
\newcommand{\D}{\mathcal D}

\newtheorem{theorem}{Theorem}[section]

\newtheorem{lemma}[theorem]{Lemma}

\theoremstyle{remark}

\numberwithin{equation}{section}

\title[A linear improvement of the $n/3$ bound]{A linear improvement of Szemer\'edi's\\ $n/3$ bound for distinct distances}
\author{Krishnendu Bhowmick}
\address{TU Chemnitz, Germany}
\email{krish.combi@gmail.com}
\date{}

\begin{document}
\begin{abstract}
Szemer\'edi proved that every set of $n$ points in the plane with no
three collinear determines at least $\lceil(n-1)/3\rceil$ distinct
distances. We prove that every such set with $n\ge4$ determines more
than $(1/3+1/200)n$ distinct distances. We count isosceles triangles
by their bases and by their apices, giving each triangle weight
equal to the square of its base length. A comparison of the lists
of distances at different points allows us to control the projections
of these bases onto lines through a common origin.
\end{abstract}
\maketitle

\section{Introduction}

For a set $P$ of $n$ points in the plane, let
\[
 \D(P)=\{|p-x|:p,x\in P,\ p\ne x\},\qquad d(P)=|\D(P)|.
\]
In this paper we assume only that no three points of $P$ are
collinear. Under this assumption, Szemer\'edi proved that
\begin{equation}\label{eq:szemeredi}
 d(P)\ge\left\lceil\frac{n-1}{3}\right\rceil
\end{equation}
and conjectured that $\lfloor n/2\rfloor$ is still the correct
lower bound. Erd\H os~\cite[pp.~100--101]{Erdos75} records the argument and
the conjecture in their stronger form concerning distances from
a single point. We give the counting proof of \eqref{eq:szemeredi}
in \cref{sec:classical-count}, following \cite[Lemma~3.1]{Sheffer}.

The conjectured bound is attained by a regular $n$-gon. The length
of a chord is determined by the number of sides on the shorter
boundary arc between its endpoints, which ranges from $1$ to
$\lfloor n/2\rfloor$. Throughout the paper cocircular subsets of
arbitrary size are allowed.
The companion note~\cite{ABrounding} improves the rounding in
\eqref{eq:szemeredi} to $\lceil(n+1)/3\rceil$ for $n\ge4$.
In this paper we obtain a linear improvement.

\begin{theorem}\label{thm:main}
Let $P$ be a set of $n\ge4$ points in $\R^2$ with no three
collinear. Then
\[
 \boxed{\displaystyle d(P)>\left(\frac13+\frac1{200}\right)n=\frac{203}{600}n.}
\]
\end{theorem}

The assumption $n\ge4$ is necessary, as an equilateral triangle
determines only one distance.

Erd\H os~\cite{Erdos46} introduced the unrestricted
distinct-distance problem in 1946. A square lattice gives
$O(n/\sqrt{\log n})$ distances, which is conjectured to be sharp.
Following earlier work including~\cite{KatzTardos,ElekesSharir},
Guth and Katz~\cite{GuthKatz} proved the lower bound
$\Omega(n/\log n)$. For convex $n$-gons, Altman~\cite{Altman63,Altman72}
proved the sharp bound $\lfloor n/2\rfloor$. Related questions
about distances from a single point are studied in
\cite{Dumitrescu06,NivaschEtAl13,OpenAIWeakPinned}.
See~\cite{BrassMoserPach,Sheffer} for further background.

McKenna~\cite{McKenna} considered the problem under the additional
assumption that no four points are cocircular. In this case he
obtained the bound $(1/3+1/40)n$ for $n\ge10^4$. We use the idea
from \cite[Section~3]{McKenna} of comparing sums of squared distances
from different points. We include the argument below. The difficulty
here is that a circle centered at a point of $P$ may contain
arbitrarily many other points of $P$.

\begin{figure}[!htb]
\centering
\begin{tikzpicture}[font=\small,>=Stealth]
 \begin{scope}[xshift=-3.3cm]
  \coordinate (x) at (-1.75,0);
  \coordinate (y) at (1.75,0);
  \coordinate (p) at (0,1.48);
  \coordinate (q) at (0,-1.32);
  \draw[black!45,dashed] (0,-1.36)--(0,1.75);
  \draw[RoyalBlue,thick] (x)--(p)--(y) (x)--(q)--(y);
  \draw[BurntOrange,very thick] (x)--(y);
  \draw (0,.16)--(.16,.16)--(.16,0);
  \fill (x) circle (1.7pt) node[left] {$x$};
  \fill (y) circle (1.7pt) node[right] {$y$};
  \fill (p) circle (1.7pt) node[right] {$p$};
  \fill (q) circle (1.7pt) node[right] {$p'$};
  \node at (0,-2.2) {One base, two apices};
 \end{scope}
 \begin{scope}[xshift=2.1cm]
  \draw[black!45] (0,0) ++(-49:2.55) arc (-49:49:2.55);
  \foreach \a in {-43,4,43}{\draw[RoyalBlue,thick] (0,0)--(\a:2.55);}
  \draw[BurntOrange,thick] (-43:2.55)--(4:2.55)--(43:2.55)--cycle;
  \fill (0,0) circle (1.7pt) node[left] {$p$};
  \foreach \a/\j in {-43/1,4/2,43/3}
    \fill (\a:2.55) circle (1.7pt) node[right] {$x_{\j}$};
  \fill[RoyalBlue] (2.091,.059) circle (2pt);
  \draw[black!65] (2.091,.059)--(1.47,-.27) node[left] {$c$};
  \node at (1.28,-2.2) {One apex, three bases};
 \end{scope}
\end{tikzpicture}
\caption{The two ways of counting weighted isosceles triangles. On the left each apex contributes
$|x-y|^2$. On the right the three orange segments are bases at the same apex $p$.
Their total weight is $3\sum_{i=1}^3|x_i-c|^2$, where $c$ is the centroid of $x_1,x_2,x_3$.}
\label{fig:weighted}
\end{figure}
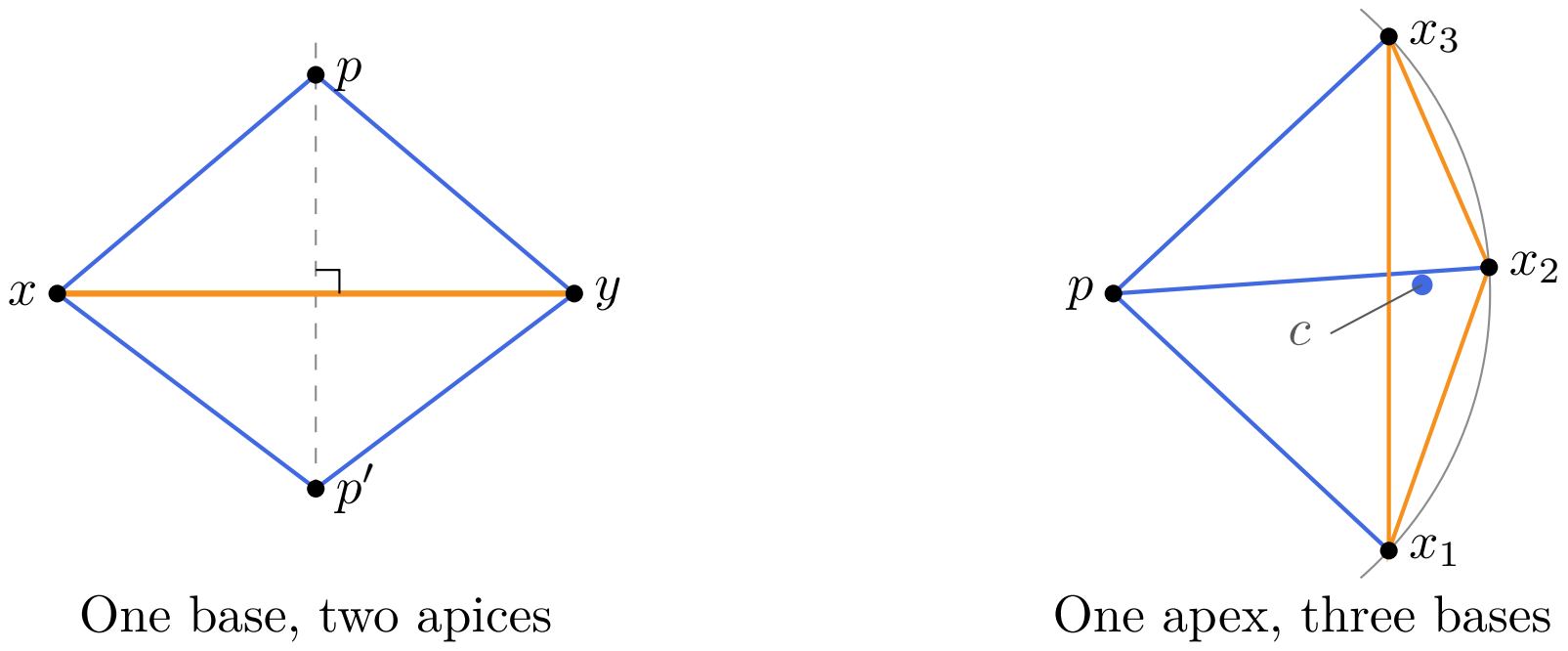

\medskip\noindent\emph{Idea of the proof.}
Fix $p\in P$. The points at a given distance from $p$ form a
\emph{distance class} at $p$. Szemer\'edi's argument counts
isosceles triangles in two ways. If $d(P)=n/3+o(n)$,
then all but $o(n^2)$ classes have size three and all but
$o(n^2)$ pairs admit two apices. We ask how the same two counts compare when
each triangle is given weight equal to the square of its base length
(\cref{fig:weighted}).

Suppose for a moment that all points lie on a circle centered
at their centroid, which we take as the origin. Points at
the same distance from $p$ have the same projection onto the line
through $0$ and $p$. Their bases are perpendicular to this line.
Averaging over the apices, at least half the mean squared radius
is accounted for by these projections, whereas the count of bases
would allow only about a third.

We first find a large subset which is close
to a circle. We compare the lists of distances at different points,
treating the diameter separately as in \cite{ABrounding}.
A few distant points might spoil this comparison. We keep them
as apices but exclude them as endpoints of bases. Finally, a class
of size greater than three can affect both the radius estimate
and the count of bases. The key to the constant in \cref{thm:main}
is that these two errors cannot both be large in the same class.

\section{Szemer\'edi's count and its equality case}\label{sec:classical-count}

Let $P$ consist of $n\ge2$ points in the plane with no three collinear.
We first show that some point of $P$ determines at least
$\lceil(n-1)/3\rceil$ distinct distances to the other points.

\medskip\noindent\emph{Counting isosceles triangles.}
List the distinct distances in $P$ as $\ell_1<\cdots<\ell_d$, where $d=d(P)$.
For $p\in P$, let $r_{pj}$ be the number of points at distance
$\ell_j$ from $p$, and let $k_p$ be the number of nonempty classes
at $p$. Each pair of points in the same class forms the base of an
isosceles triangle with apex $p$. Thus the number of triangles
counted with a specified apex and an unordered base is
$I=\sum_{p,j}\binom{r_{pj}}2$. An equilateral triangle contributes
once for each of its three possible apices.

Now fix the base. Its apex must lie on the perpendicular bisector,
which contains at most two points of $P$. Hence $I\le 2\binom n2$.
Since $\sum_j r_{pj}=n-1$, we obtain
\begin{equation}\label{eq:classical-squares}
 \sum_{p,j}r_{pj}^2=n(n-1)+2I\le 3n(n-1).
\end{equation}
At $p$, the $n-1$ other points lie on $k_p$ concentric circles.
Cauchy--Schwarz gives
$\sum_j r_{pj}^2\ge (n-1)^2/k_p$. If $K=\max_{p\in P}k_p$,
summing over $p$ gives $n(n-1)^2/K\le 3n(n-1)$. Some point
therefore determines at least $\lceil(n-1)/3\rceil$ distances.

\medskip\noindent\emph{Can $3d=n-1$ hold?}
For the total number of distinct distances we have the slightly stronger bound
\[
 d(P)\ge \left\lceil\frac n3\right\rceil .
\]
A proof using the diameter graph appears in \cite[Section~1]{Wave1082}.
We give a proof using the centroid, since we shall need the
same identity when the class sizes are close to three.
Suppose $d=(n-1)/3$. At each $p$ use all $d$ global
distances, including those for which $r_{pj}=0$. Cauchy--Schwarz gives
$\sum_j r_{pj}^2\ge(n-1)^2/d=3(n-1)$ for every $p$.
By \eqref{eq:classical-squares}, equality holds for every $p$.
Thus $r_{pj}=3$ for every $p$ and $j$. Also, $I=2\binom n2$,
so every base admits exactly two apices. Since each distance
occurs three times from every point, the sum
\[
  \sum_{x\in P}|p-x|^2=3\sum_{j=1}^d\ell_j^2
\]
is independent of $p$. To see what this says geometrically, let
$o$ be the centroid of $P$. Expanding the squares and using
$\sum_{x\in P}(x-o)=0$ gives
\begin{equation}\label{eq:classical-centroid}
  \sum_{x\in P}|p-x|^2
  =n|p-o|^2+\sum_{x\in P}|x-o|^2 .
\end{equation}
It follows that all points of $P$ lie on a circle centered at $o$.
Its radius is positive, so each $p\in P$ differs from $o$.
A circle of radius $\ell_j$ centered at $p$ therefore meets the
common circle in at most two points, contradicting $r_{pj}=3$.
We have shown $d>(n-1)/3$, which gives the claimed integer bound.
It gains one distance over \eqref{eq:szemeredi} when $n\equiv1\pmod3$.

\medskip\noindent\emph{How many copies of each distance should we expect?}
When $d$ is close to $n/3$, we want to measure how far the list
$(r_{p1},\ldots,r_{pd})$, which we call the row at $p$, is from
the constant row $(3,\ldots,3)$. The diameter deserves special treatment.
It has average multiplicity at most two at the
vertices of the convex hull, and is absent at all other points.
We therefore compare each row with the list having three copies of
each distance except the diameter, of which we take two. Put
\[
 c_j=\begin{cases}3&j<d,\\2&j=d,\end{cases}
 \quad a_{pj}=(r_{pj}-c_j)_+,\quad
 e_p=\sum_j a_{pj},\quad b_p=\sum_j\binom{a_{pj}+1}2 ,
\]
where $v_+=\max\{v,0\}$. To obtain the row at $p$ from this list
we add $e_p$ terms and delete $e_p+Q$ terms, where $Q=3d-n$.
Let $M=n(n-1)-I$ count the missing apices.

From now on suppose, for a contradiction, that $n\ge4$ and
$d\le 203n/600$. By \cite[Theorem~1]{ABrounding} we have
$1\le Q\le0.015n$. In particular $n\ge67$.
All terminating decimals below are exact.

\begin{lemma}\label{lem:budget}
Writing $B=0.016125$, we have $M+\sum_p b_p\le Bn^2$.
\end{lemma}
\begin{proof}
First compare all classes, including the diameter, with three.
Put $t_{pj}=r_{pj}-3$. By \eqref{eq:classical-squares} and the definition of $M$,
\[
 \sum_{p,j} t_{pj}=-n(Q+1),\qquad
 \sum_{p,j}t_{pj}^2=3n(Q+1)-2M.
\]
Adding and dividing by two gives
$M+\sum_{p,j}t_{pj}(t_{pj}+1)/2=n(Q+1)$.
For $j<d$ each summand dominates $\binom{a_{pj}+1}2$.

Let $N$ be the number of hull vertices. Every diameter has both
endpoints on the hull, since the disk centered at either endpoint
and passing through the other contains $P$ and has a supporting
line there. For each interior point the two contributions from
the diameter column are three and zero, respectively. At a hull vertex the difference
between these two contributions is at least $2-r_{pd}$, by direct
substitution. These differences have nonnegative sum by the planar
diameter theorem \cite[Theorem~3]{Erdos46}, applied to the hull vertices.
By Altman's theorem \cite[Theorem~3]{Altman72}, $N\le2d+1$. Thus
\[
 M+\sum_p b_p\le n(Q+1)-3(n-N)
 \le nQ+2Q+3\le nQ+5Q^2\le Bn^2.\qedhere
\]
\end{proof}

\section{Choosing the origin}\label{sec:centre}

We shall use only a subset $G$ of $g\ge2$ points as endpoints of
bases. All $n$ points may still serve as apices. Write
\[
 i=n-g,\quad k=i/g,\quad z_x=|x|^2,\quad
 \mu=\frac1g\sum_{x\in G}x,\quad \omega_x=e_x/g.
\]
In the equality case considered in \cref{sec:classical-count},
identical rows gave equal radii about the centroid by
\eqref{eq:classical-centroid}. We now want similar rows to give
similar radii. A single distant point outside $G$ can dominate
the sum of squared distances. We therefore replace each squared
distance $v$ by $f(v)=\min\{v,1\}$ and adjust the origin accordingly.

The next lemma bounds the squared radii by an interval whose
width depends on $Q$ and the number of excluded points. Extra
copies at $x$ may push $z_x$ outside the interval. We keep track
of which end of the interval they affect.

\begin{lemma}\label{lem:centre}
Put $h=0.085$. We can translate and scale $P$ so that
$\max_{x\in G}|x|=1/2$, $|\mu|\le k/2$, and for some $\lambda_0$,
with $\Lambda=\max\{h,\lambda_0\}$, every $x\in G$ satisfies
\begin{equation}\label{eq:radii}
 \lambda_0-\omega_x\le z_x\le
 \Lambda\left(1+\frac{Q/g+0.42k}{h}\right)+\omega_x .
\end{equation}
More precisely, if $Y_x=\sum_j a_{xj} f(\ell_j^2)$ is the weight
of the added terms at $x$, then in the lower bound we may replace
$\omega_x$ by $(e_x-Y_x)/g$, and in the upper bound by $Y_x/g$.
\end{lemma}

\begin{proof}
For $|x|\le1/2$ and $r=|y|$ approximate $f(|x-y|^2)$ by a linear
function of $|x-y|^2$ plus a constant. For $r\le1/2$ use the
identity and for $r\ge3/2$ use the constant one. Otherwise use
the chord of the graph of $f$ on $[a,b]=[(r-1/2)^2,(r+1/2)^2]$,
as in \cref{fig:clip}. Write
\[
 f(|x-y|^2)=\alpha_y|x-y|^2+\beta_y+\varepsilon_{xy}.
\]
In the middle range $\alpha_y=(1-a)/(2r)$, and the maximum
gap is $\rho_y=\alpha_y(b-1)$. We need a lower bound as well.
Put $\tau_y=\min\{\alpha_y,(1-\alpha_y)(2r-1)\}$ in this range
and $\tau_y=\rho_y=0$ elsewhere. Then
\begin{equation}\label{eq:gap}
 \tau_y(1/4-z_x)\le\varepsilon_{xy}\le\rho_y,\qquad
 \rho_y-(1/4-h)\tau_y\le0.42 .
\end{equation}
Indeed, for $v=|x-y|^2$ the gap is the smaller of
$(1-\alpha_y)(v-a)$ and $\alpha_y(b-v)$. Use
$v-a\ge(2r-1)(1/4-z_x)$ and $b-v\ge1/4-z_x$.
For the numerical inequality put $t=r-1\in[-1/2,1/2]$.
For the two choices in the minimum, $2r(0.42-\rho_y+0.165\tau_y)$
is respectively
\[
 \begin{split}
 t^2(t^2+4t+3.335)-0.325t+0.02625,\\
 t^2(t^2+4.33t+4.655)+0.7475t+0.10875 .
 \end{split}
\]
Replacing the parentheses by $1.335$ and $2.49$, respectively,
gives positive quadratics.

We choose coordinates with $\sum_{y\in P}\alpha_y y=0$.
In the original coordinates put $D(o)=2\max_{x\in G}|x-o|$,
which is positive since $g\ge2$. Map each point $o$ of the convex
hull of $P$ to the weighted centroid of $P$ with weights evaluated
at $r=|y-o|/D(o)$. The weights are continuous, nonnegative and
equal to one on $G$. Brouwer's theorem gives a fixed point $o$.
Replace $y$ by $(y-o)/D(o)$. Since $r\alpha_y\le1/2$, we have
$g|\mu|=|\sum_{y\notin G}\alpha_y y|\le i/2$.

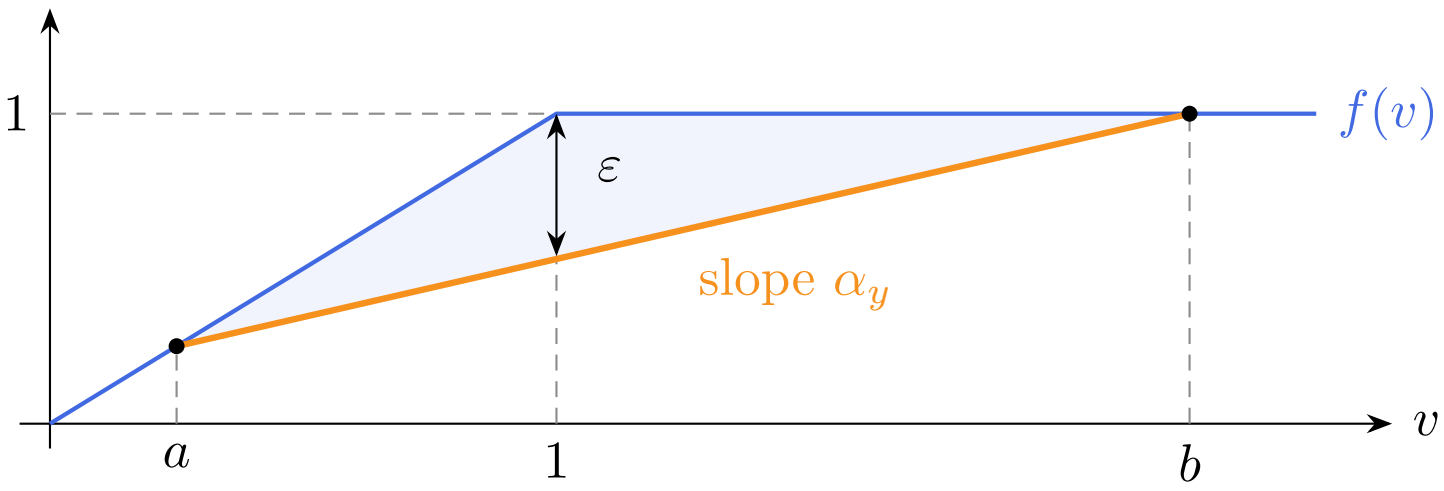
\begin{figure}[!ht]
\centering
\begin{tikzpicture}[font=\small,>=Stealth,x=3.35cm,y=2.05cm]
 \fill[RoyalBlue!7] (.25,.25)--(1,1)--(2.25,1)--cycle;
 \draw[->] (-.06,0)--(2.65,0) node[right] {$v$};
 \draw[->] (0,-.08)--(0,1.34);
 \draw[black!45,densely dashed] (.25,0)--(.25,.25) (2.25,0)--(2.25,1)
  (1,0)--(1,.535) (0,1)--(1,1);
 \draw[RoyalBlue,thick] (0,0)--(1,1)--(2.5,1) node[right] {$f(v)$};
 \draw[BurntOrange,very thick] (.25,.25)--(2.25,1);
 \draw[<->] (1,.54)--(1,1);
 \node[anchor=west] at (1.04,.82) {$\varepsilon$};
 \foreach \x/\lab in {.25/a,1/1,2.25/b} \node[below] at (\x,0) {$\lab$};
 \node[left] at (0,1) {$1$};
 \node[BurntOrange,below right] at (1.24,.60) {slope $\alpha_y$};
 \fill (.25,.25) circle (1.5pt) (2.25,1) circle (1.5pt);
\end{tikzpicture}
\caption{The chord and the error in \eqref{eq:gap} for
$r=1$. The vertical gap is largest at the bend of the graph.
Only points outside $G$ can contribute to this error.}
\label{fig:clip}
\end{figure}

Put $T_0=\sum_y\alpha_y$, $Z_0=\sum_y(\alpha_y z_y+\beta_y)$,
$S=\sum_j c_j f(\ell_j^2)$ and set
\[
 T_0\lambda_0=S-Q-Z_0-\sum_y\rho_y.
\]
The cross term vanishes in the sum over $y$. Comparing with our
list of distances gives
\[
 S+Y_x-e_x-Q\le\sum_y f(|x-y|^2)
 =T_0z_x+Z_0+\sum_y\varepsilon_{xy}\le S+Y_x .
\]
This gives $T_0(z_x-\lambda_0)\ge Y_x-e_x$. In the other direction
\[
 (T_0-\textstyle\sum_y\tau_y)(z_x-\Lambda)
 \le Q+Y_x+\sum_y\bigl(\rho_y-(1/4-\Lambda)\tau_y\bigr).
\]
Only the $i$ points outside $G$ can contribute to the last sum,
each by at most $0.42+\Lambda-h\le0.42\Lambda/h$ by \eqref{eq:gap}.
As $T_0-\sum_y\tau_y\ge g$, this proves the lemma.
\end{proof}

\section{Choosing the endpoints}\label{sec:choose}

Start with $G=P$. Apply \cref{lem:centre} and stop if
$\lambda_0\ge h$. Otherwise remove a point $p$ of maximum radius
from $G$ and repeat, choosing the origin and scale afresh.
The numbers $e_x,b_x$ always refer to $P$. The point of the
following estimate is that a large radius requires many extra
copies of long distances.

\begin{lemma}\label{lem:remove}
If $t=i/n<0.11$ and $p$ is the next point removed, then
$b_p/n\ge0.202-t$.
\end{lemma}
\begin{proof}
Put $F=1-t=g/n$. At $p$ we have $z_p=1/4$ and $\Lambda=h$.
The sharper upper bound in \cref{lem:centre} gives
\[
 e_p/n\ge Y_p/n\ge (1/4-h)F-0.015-0.42t=0.15-0.585t.
\]
Summing this estimate over the previous removals and using
\cref{lem:budget} gives
\[
 n^{-2}\sum_{x\in G}e_x\le B-0.15t+0.2925t^2.
\]
To improve the estimate, observe that for $x\in G$,
\[
 |p-x|^2\le(1/2+\sqrt{z_x})^2\le 7/16+7z_x/3\le C+7\omega_x/3,
 \qquad C=\frac7{16}+\frac73\left(h+\frac{0.015+0.42t}{F}\right).
\]
The middle inequality follows by completing a square. Here
$2/3<C<1$. A class with $a=a_{pj}\ge2$ contributes at most
$a\le C\binom{a+1}2$ to $Y_p$. For $a=1$ the contribution beyond
$C$ is at most $(f(\ell_j^2)-C)_+$. Charge a quarter of this
excess to each point of the class. There are four points unless
the distance is the diameter. In that case there are three, and
the unassigned quarter is at most $(1-C)/4$. Thus
\[
 Y_p\le Cb_p+\frac7{12}\sum_{x\in G}\omega_x+\frac{i+1}4(1-C).
\]
Since $1/n\le0.015$, it remains to check
\[
 F\left(0.15-0.585t-\frac{t+0.015}4(1-C)-C(0.202-t)\right)
 -\frac7{12}(B-0.15t+0.2925t^2)>0 .
\]
Multiplying by $4800000$ gives $5254000t^2-592509t+18485>0$,
a quadratic with negative discriminant.
\end{proof}

\begin{lemma}\label{lem:selection}
The procedure stops with $k<0.123$. Put
\[
 s=k/0.123,\qquad H=0.18+0.63s,\qquad E=0.19(1-s).
\]
There is a $\lambda\ge h$ such that $z_p\ge\lambda$ outside $G$.
For $x\in G$ write $w_x=z_x/\lambda-1$. Then
\begin{equation}\label{eq:local}
 g\lambda(-w_x)_+\le e_x-Y_x,\qquad
 g\lambda(w_x-H)_+\le Y_x,\qquad
 M+\sum_{x\in G} b_x\le g^2\lambda E .
\end{equation}
\end{lemma}
\begin{proof}
After $i$ removals starting with fewer than $0.11n$ points
removed at each step, \cref{lem:remove} gives
\[
 n^{-2}\sum_{p\notin G}b_p\ge J(t):=0.202t-t^2/2,\qquad t=i/n .
\]
Put $t_0=0.123/1.123<0.11$. At the first step with $t\ge t_0$
we would have $t<t_0+0.015<0.125$ and hence
$J(t)\ge J(t_0)>0.016126>B$, a contradiction.
Thus the process stops. The last bound of \eqref{eq:local} follows since
\[
 \frac{(1+k)^2(B-J(t))}{h}
 =\frac{B(1+k)^2-0.202k(1+k)+k^2/2}{h}\le E .
\]
The quadratic is convex, and the inequality holds at $k=0,0.123$.

To locate a removed point $p$, work in the final coordinates.
Let $o$ and $r=|p-o|$ be the origin and maximum radius just
before its removal. The earlier and final weights $\alpha'_y,\alpha_y$
are both one on the final $G$, so
\[
 go=\sum_{y\notin G}\bigl(\alpha'_y(y-o)-\alpha_y y\bigr).
\]
Project onto $o/|o|$ if $o\ne0$. Positive projections of the first
and second terms would require $y\cdot o>|o|^2$ and $y\cdot o<0$,
respectively. Their norms are at most $r$ and $1/2$, since the
earlier normalization divides lengths by $2r$ in these coordinates.
Hence $|o|\le k\max\{r,1/2\}$. As $r+|o|\ge1/2$, it follows that
$|p|\ge r-|o|\ge1/2-k$, by considering $r\ge1/2$ and $r<1/2$.

Take $\lambda=\min\{\lambda_0,(1/2-k)^2\}\ge h$.
The first two inequalities in \eqref{eq:local} follow from
\cref{lem:centre} if $\lambda=\lambda_0$, and otherwise from its
lower bound and $z_x\le1/4$. Indeed
\[
 \frac{0.015+0.435k}{h}\le H,\qquad
 \frac1{4(1/2-k)^2}-1\le H
\]
by convexity and the two endpoint values.
\end{proof}

\section{Weighting the bases}\label{sec:weighted}

Keep the set $G$ and the coordinates given by \cref{lem:selection}.
For a function of $x$ write $\langle f\rangle=g^{-1}\sum_{x\in G} f(x)$.
Put
\[
 A=\langle z\rangle,\qquad V=\langle(z-A)^2\rangle,\qquad
 R_-=\langle(-w)_+\rangle,\quad R_+=\langle(w-H)_+\rangle,\quad D=R_-+R_+ .
\]
Thus $D$ is the mean distance of $w_x$ from $[0,H]$. By
\eqref{eq:local}, $D\le\sum_{x\in G}e_x/(g^2\lambda)\le E$.

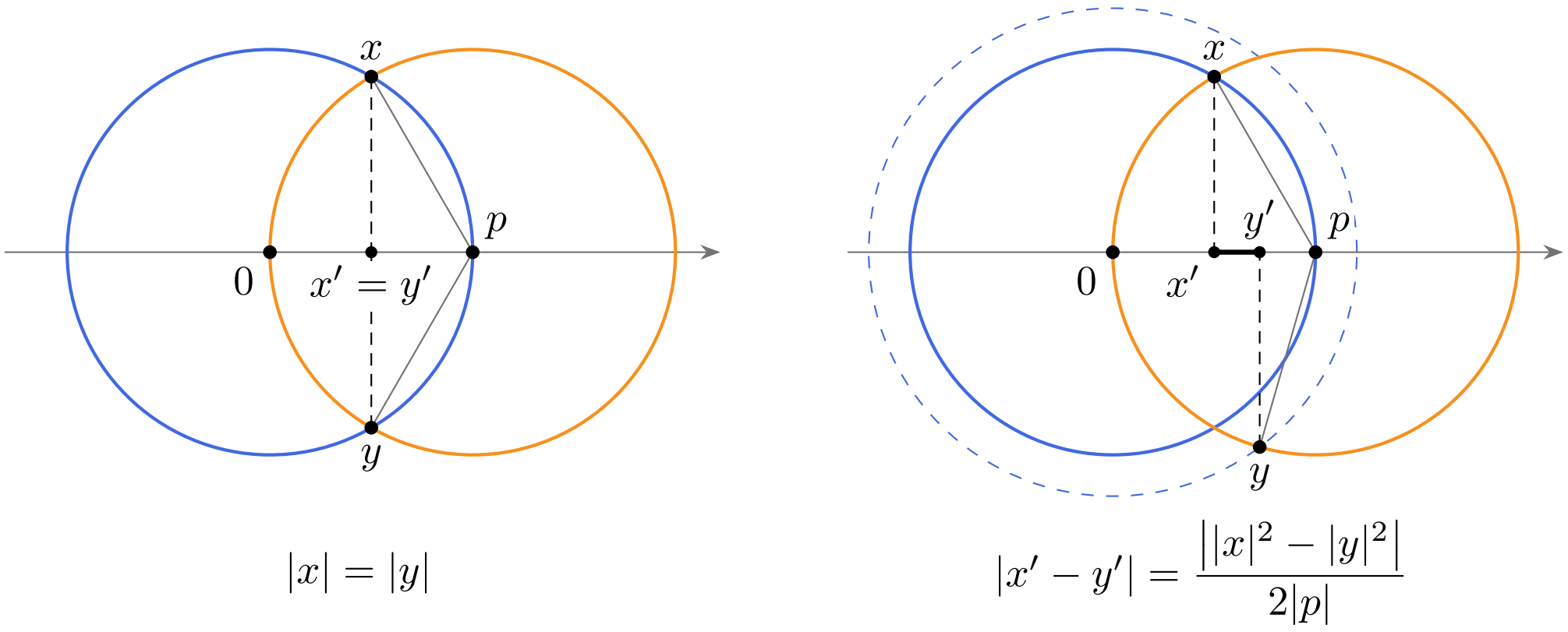
\begin{figure}[!htb]
\centering
\begin{tikzpicture}[font=\small,>=Stealth]
 \foreach \shift/\ang/\lab in {0/120/0,7.15/106/1}{
 \begin{scope}[xshift=\shift cm]
  \coordinate (O) at (0,0);
  \coordinate (P) at (1.72,0);
  \coordinate (X) at ($(P)+(120:1.72)$);
  \coordinate (Y) at ($(P)+(-\ang:1.72)$);
  \coordinate (D) at (X |- O);
  \coordinate (F) at (Y |- O);
  \draw[thin,black!55,->] (-2.25,0)--(3.82,0);
  \draw[RoyalBlue,thick] (O) circle (1.72);
  \ifnum\lab=1
   \draw[RoyalBlue,dashed] (O) circle ({3.44*cos(53)});
  \fi
  \draw[BurntOrange,thick] (P) circle (1.72);
  \draw[black!55] (P)--(X) (P)--(Y);
  \draw[black,densely dashed] (X)--(D) (Y)--(F);
  \foreach \pt in {X,Y,P,O} \fill (\pt) circle (1.65pt);
  \node[above=3pt,fill=white,inner sep=1pt] at (X) {$x$};
  \node[below=3pt,fill=white,inner sep=1pt] at (Y) {$y$};
  \node[below left] at (O) {$0$};
  \node[above right=2pt,fill=white,inner sep=1pt] at (P) {$p$};
  \fill (D) circle (1.45pt);
  \ifnum\lab=1
   \fill (F) circle (1.45pt);
   \draw[very thick,black] (D)--(F);
   \node[below left=2pt,fill=white,inner sep=1pt] at (D) {$x'$};
   \node[above=2pt,fill=white,inner sep=1pt] at (F) {$y'$};
   \node at (.75,-2.72) {$|x'-y'|=\dfrac{\bigl||x|^2-|y|^2\bigr|}{2|p|}$};
  \else
   \node[below=2pt,fill=white,inner sep=1pt] at (D) {$x'=y'$};
   \node at (.75,-2.72) {$|x|=|y|$};
  \fi
 \end{scope}}
\end{tikzpicture}
\caption{The orange circle is centered at the apex $p$. The blue
circles are centered at the chosen origin. On the left the
projections coincide. On the right the black segment measures
the separation of the projections.}
\label{fig:project}
\end{figure}

For an apex $p\in P$ set $v_p=p/\max\{|p|,\sqrt\lambda\}$. This is
a unit vector except when $p$ lies inside the circle of radius
$\sqrt\lambda$. For $x,y$ equidistant from $p$ we have
\begin{equation}\label{eq:chord}
 2p\cdot(x-y)=z_x-z_y .
\end{equation}
Thus the separation of the projections in \cref{fig:project}
is controlled by the difference of the squared radii.
We shall estimate
\[
 L=\frac1{g^2}\sum_{p\in P}\sum_{x\in G}\bigl(v_p\cdot(x-\mu)\bigr)^2 .
\]

At each $p$ split $G$ into distance classes, including $\{p\}$ if
$p\in G$. For a class $C$ of size $m$ and centroid $c$, put
$S_C=\sum_{x\in C}|x-c|^2$. The total squared length of its bases
is $mS_C$. The contribution beyond $3S_C$ is our second source
of error, in addition to the missing apices. Write
\[
 U_p=\sum_C(m-3)_+ S_C,\qquad
 U=\frac{M+\sum_{p\in P}U_p}{g^2\lambda}.
\]

\begin{lemma}\label{lem:weighted}
We have
\[
 3L\le(1+3k)(A-|\mu|^2)+\lambda U+\frac{V}{2\lambda}.
\]
\end{lemma}
\begin{proof}
Sum $mS_C$ over all classes and apices. Counting by bases gives
at least $2g^2(A-|\mu|^2)-M$, since the bases have length at most
one. For an upper bound put $N_p(x)=|x|^2-(v_p\cdot x)^2\ge0$.
The centroid minimizes the sum of $N_p(x-c)$ over translations.
Consequently
\[
 mS_C\le 3\sum_{x\in C}N_p(x-\mu)
       +(m-3)_+ S_C
       +\frac1{4\lambda}\sum_{\{x,y\}\subseteq C}(z_x-z_y)^2 .
\]
Indeed, in $\min\{m,3\}S_C$ we use the factor three for the
$N_p$ part and the factor $m$ for the projection part. The latter is
bounded by
\[
 m\sum_{x\in C}(v_p\cdot(x-c))^2
 =\sum_{\{x,y\}\subseteq C}(v_p\cdot(x-y))^2
 \le\frac1{4\lambda}\sum_{\{x,y\}\subseteq C}(z_x-z_y)^2
\]
by \eqref{eq:chord}. Each pair occurs in at most two classes over all
apices, so the last terms sum to at most $g^2V/(2\lambda)$.
The first terms sum to $3ng(A-|\mu|^2)-3g^2L$. Comparing with
the lower bound and using $n/g=1+k$ proves the lemma.
\end{proof}

\subsection{How the two errors interact}
The more the added copies change the squared radius of an apex,
the less they can contribute to $U$. To see why, consider a class
of four points in $G$ at an apex $p\in G$. For a very short distance the points are close
to their apex. For a distance close to one, they are close to
its reflection in the origin. Either way the class has small spread.

We shall bound $U$ twice. First we use the upper bound on the
radii. Then we exploit the fact that a large deviation at $p\in G$
forces either $Y_p$ or $e_p-Y_p$ to be small compared with $e_p$.

\begin{lemma}\label{lem:interaction}
Put $P_0=0.19+0.05s$. Then
\begin{equation}\label{eq:interaction}
 U\le \frac34P_0+\frac{E-D}4
      -\frac{15}4(D-0.8E)_++\frac23(1+k)R_+ .
\end{equation}
\end{lemma}
\begin{proof}
We first give an estimate valid at all apices. Fix a class with $a=m-3\ge1$.
Since $S_C\le\sum_{x\in C}z_x$ and $z_x\le1/4$,
\[
 a S_C
 \le m\left(\frac{a-2/3}{4}+\frac23\lambda(1+H)\right)
       +\frac23\lambda\sum_{x\in C}(w_x-H)_+ .
\]
The first term is at most
\[
 \frac{\lambda}{h}\frac{m(a-1/4)}4
 \le \frac{3\lambda}{4h}\binom{a+1}2 ,
\]
using $\lambda\ge h$, $h(1+H)\le5/32$ and
$(a-1)(a-3/2)\ge0$. Since $a\le a_{pj}$ for the corresponding
class of $P$, summing yields
\begin{equation}\label{eq:cap}
 U_p\le\frac{3\lambda}{4h}b_p+\frac23 g\lambda R_+ .
\end{equation}
Now $Bn^2/(g^2 h)\le P_0$ by convexity in $s$, and
$M/(g^2\lambda)\le E-D$ by \eqref{eq:local}.
Thus \eqref{eq:cap} and \cref{lem:budget} give \eqref{eq:interaction}
without the negative term.

For a second bound, retain \eqref{eq:cap} only outside $G$.
For $p\in G$ and a class at distance $\ell_j$ we have
\[
 S_C\le m\min\{1/4,\ell_j^2,1-\ell_j^2\}
\]
by trying $0,p,-p$ as centers. Indeed
$|x+p|^2=2|x|^2+2|p|^2-\ell_j^2\le1-\ell_j^2$.
Writing $m=4+(a-1)$ and using $a\le a_{pj}$ therefore gives
\[
 U_p\le4\min\{Y_p,e_p-Y_p\}+\tfrac12(b_p-e_p)
 \le4b_p-4g\lambda\bigl((-w_p)_++(w_p-H)_+\bigr).
\]
Here the first inequality sums the two bounds separately,
using $f(\ell_j^2)=\ell_j^2$ on classes in $G$.
For the second, only one of the two deviations can be positive,
so we can use \eqref{eq:local}.
Summing \eqref{eq:cap} over the outside apices contributes
at most $\tfrac23 kR_+$ from its last term after normalization.
Since $\lambda\ge h$, we have
\[
 \frac34 P_0\ge\frac{3(M+\sum_p b_p)}{4hg^2}
 \ge\frac{3\sum_{p\notin G} b_p}{4hg^2}
   +\frac{3(M+\sum_{p\in G} b_p)}{4\lambda g^2}.
\]
This covers the first term of \eqref{eq:cap} in full for the
outside apices. The remaining cost is at most
\[
 \frac{13}{4}\frac{M+\sum_{p\in G}b_p}{g^2\lambda}-4D
 \le \frac{13}4 E-4D .
\]
Replacing $kR_+$ by $(1+k)R_+$ and taking the smaller of the
last bound and $(E-D)/4$ proves the lemma. The two bounds
agree when $D=0.8E$.
\end{proof}

\section{Proof of \texorpdfstring{\cref{thm:main}}{Theorem 1.1}}

\subsection{Averaging the projections}
Put $u=\langle w\rangle=A/\lambda-1$ and
\[
 \nu=0.045s,\qquad T=1+H/2,\qquad Y=H/2+Tk+\nu .
\]
In particular $|\mu|^2/\lambda\le k^2/(4h)\le\nu$. We use $T$,
the midpoint of $[1,1+H]$, to compare the directions of the
apices with the positions of the endpoints.

Identify the plane with $\mathbb C$. For complex numbers $v,x$,
$2(v\cdot x)^2=|v|^2|x|^2+\operatorname{Re}(x^2\overline{v^2})$.
Writing $X=\langle(x-\mu)^2\rangle$ and $Z=g^{-1}\sum_{p\in P}v_p^2$
for the sums of the complex squares, both normalized by $g$, we get
\[
 2L=(A-|\mu|^2)(1+k-R_-)+\operatorname{Re}(X\overline Z).
\]
Indeed the total loss in squared norms of $v_p$ is $gR_-$,
since the apices outside $G$ give unit vectors. For $x\in G$,
\[
 |x^2-T\lambda v_x^2|/\lambda\le H/2+(w_x-H)_+ .
\]
For $w_x\ge0$ the left side is $|w_x-H/2|$ and otherwise it
is $(1+w_x)H/2$. As $X=\langle x^2\rangle-\mu^2$, we obtain
$|X-T\lambda Z|\le\lambda(Y+R_+)$. Expanding $|X+T\lambda Z|^2\ge0$
now gives
\[
 \operatorname{Re}(X\overline Z)\ge
 -\frac{|X-T\lambda Z|^2}{4T\lambda}\ge-\frac{\lambda(Y+R_+)^2}{4T}.
\]

We also need the variance of $w$. Since $-1\le w_x\le 1/(4h)-1<1.95$,
\[
 V/\lambda^2=Hu-u^2+\langle w(w-H)\rangle
 \le Hu-u^2+(1+H)R_-+1.95R_+ .
\]
Indeed the product is nonpositive on $[0,H]$, and outside this
interval we bound one factor by its maximum absolute value on
the corresponding side. Combining these estimates with
\cref{lem:weighted} gives
\begin{equation}\label{eq:last}
 \begin{split}
 \left(\tfrac12-\tfrac32(k+R_-)\right)(1+u-\nu)
 \le U+\frac{3(Y+R_+)^2}{8T}
       +\frac{Hu-u^2+(1+H)R_-+1.95R_+}{2}.
 \end{split}
\end{equation}
The coefficient on the left is positive since $k+R_-\le k+E\le0.19$.

\subsection{The final comparison}
Insert \eqref{eq:interaction} in \eqref{eq:last}. We show that
even the most favorable distribution of the deviations leads to
a contradiction.

First, we may put all the deviation on the lower side of the
interval, replacing $R_-$ by $D$ and $R_+$ by zero in the inequality.
Indeed $u\ge-R_-\ge-E$,
so the left side falls by at least $\tfrac32(1-E-\nu)R_+$.
The right side falls by at most
\[
 \left(\frac23(1+k)+\frac{0.95-H}2+\frac38(2Y+E)\right)R_+ ,
\]
using $T\ge1$ and $R_+\le E$. The coefficient here is convex in
$s$ and is smaller than $\tfrac32(1-E-\nu)$ at $s=0,1$.

Write $c=1/2-3(k+D)/2$. Minimizing
$u^2/2+(c-H/2)u$ over all real $u$ gives
\[
 c(1-\nu)-\tfrac12(c-H/2)^2-\tfrac12(1+H)D
 -\frac34 P_0-\frac{E-D}4+\frac{15}4(D-0.8E)_+
 \le\frac{3Y^2}{8T}.
\]
The left side is minimized at $D=0.8E$. Indeed, before the
positive part is added its derivative with respect to $D$ is
\[
 -\tfrac32(1-\nu)+\tfrac32(c-H/2)-\tfrac12(1+H)+\tfrac14 ,
\]
which lies between $-3$ and $0$ since $0.215\le c\le1/2$.
The positive part increases the slope by $15/4$ at $0.8E$.

At this minimum the left side is
\[
 0.013758+0.094473s+0.009066375s^2.
\]
On the other hand $Y$ is positive and convex and $T$ is positive
and affine, so $Y^2/T$ is convex by Cauchy--Schwarz. The right
side is less than $0.003$ at zero and $0.104$ at one, hence less
than $0.003+0.101s$ throughout. This is strictly smaller than
the displayed quadratic for $0\le s\le1$, a contradiction.
\hfill$\square$

\section*{AI involvement in this research}
The author used OpenAI Codex to develop the weighted counting
argument and its refinements, search for and check the constants,
and assist with drafting, revision and the preparation of figures.

\begingroup
\setlength{\parskip}{0pt}
\linespread{1}\selectfont
\raggedright
\hypersetup{hidelinks}
\makeatletter
\renewcommand{\@biblabel}[1]{#1.}
\makeatother
\bibliographystyle{abbrv}
\bibliography{references}
\endgroup
\end{document}